\documentclass[10pt,letterpaper,reqno]{amsart}
\usepackage{amsmath,amssymb}
\usepackage{microtype}
\usepackage[hidelinks,bookmarksnumbered]{hyperref}
\hypersetup{
  pdftitle={The Finite Basis Problem for Matrix and Polycyclic Groups},
  pdfsubject={Finite bases of group identities and the classification of fields},
  pdfkeywords={group identities, finite basis problem, matrix groups, polycyclic groups},
  pdfauthor={},
  pdfdisplaydoctitle=true
}

\newtheorem{theorem}{Theorem}[section]
\newtheorem{proposition}[theorem]{Proposition}
\newtheorem{lemma}[theorem]{Lemma}

\newcommand{\Z}{\mathbb Z}
\newcommand{\F}{\mathbb F}
\newcommand{\Q}{\mathbb Q}
\DeclareMathOperator{\Id}{Id}
\DeclareMathOperator{\GL}{GL}
\DeclareMathOperator{\Mat}{Mat}
\DeclareMathOperator{\aug}{aug}
\DeclareMathOperator{\topc}{top}
\newcommand{\eps}{\varepsilon}
\newcommand{\M}{\mathcal M}
\newcommand{\TT}{\mathcal T}
\title[The Finite Basis Problem for Matrix and Polycyclic Groups]
  {The Finite Basis Problem for\\ Matrix and Polycyclic Groups}

  \author{Mengya Yue}
\address{School of Mathematics, Northwest University, Xi'an, 710127, Shaanxi, P.R. China}
\email{myayue@yeah.net}

\date{}

\begin{document}

\begin{abstract}
We give negative answers to two questions of A.~L.~Shmel'kin
posed in the first issue of the
\hyperlink{cite.KM1965}{\emph{Kourovka Notebook} (1965)}.
More precisely, we construct a nonfinitely based polycyclic
subgroup of $\mathrm{GL}_{20}(\mathbb Z)$. We also prove that all
matrix groups over a field $K$ are finitely based if and only if
$K$ is finite.
\end{abstract}
\maketitle

\section{Background and motivation}\label{intro}

\subsection{The finite basis problem}
Throughout the paper we consider groups in the language of
multiplication, inversion, and the identity element. A set $\Sigma$
of identities of a group $G$ is called an \emph{equational basis}
for $G$ if every identity of $G$ follows from $\Sigma$ and the group
axioms. A group is \emph{finitely based} if it admits a finite
equational basis and \emph{nonfinitely based} otherwise.

By the theorem of Oates and Powell~\cite{OP}, every finite group
is finitely based. In the first issue of the \emph{Kourovka
Notebook}~\cite{KM1965}, Shmel'kin asked whether every polycyclic
group is finitely based and whether the same holds for matrix
groups, at least over fields of characteristic zero. Both questions
are recorded in the twenty-first edition~\cite[p.~6]{KM2026}.
The latter question also appears in Sapir's monograph~\cite{Sapir}.

\subsection{Main results}
By a \emph{matrix group over a field $K$} we mean a subgroup of
$\GL_d(K)$ for some positive integer $d$. If $K$ is finite, then
every matrix group over $K$ is finite and hence finitely based.
Our first result shows that the converse holds.

\begin{theorem}\label{main}
Let $K$ be a field. Then all matrix groups over $K$ are
finitely based if and only if $K$ is finite.
\end{theorem}

In the case of fields of characteristic zero we obtain the
following stronger result.

\begin{theorem}\label{polycyclic}
There exists a nonfinitely based polycyclic subgroup of $\GL_{20}(\Z)$.
\end{theorem}

Indeed, if $K$ is a field of characteristic zero, the embedding of
$\Z$ into $K$ induces an embedding of $\GL_{20}(\Z)$ into
$\GL_{20}(K)$. Thus Theorem~\ref{polycyclic} alone gives negative
answers to both questions of Shmel'kin.

\subsection{Outline of the proofs}
Any finite set of identities involves only finitely many variables.
For each of the groups $G$ that we construct and each positive
integer $\ell$, we shall exhibit an identity of $G$ which does not
follow from the identities of $G$ in at most $\ell$ variables.
The same group $G$ will serve for all $\ell$.

In Section~\ref{sec:words} we define a sequence of words $f_n$,
using successive conjugates by a product of commutators as in the
construction of Newman~\cite[p.~344]{Newman}. In
Section~\ref{sec:groups} we construct a matrix group over each
infinite field and show that it satisfies the identities
$f_n\approx1$.

The main step is Proposition~\ref{common}. In Section~\ref{sec:arbitrary}
we establish two properties of the identities of our matrix groups.
Using these properties, we define in Section~\ref{sec:weight} a
homomorphism which does not vanish on $f_n$. In
Sections~\ref{sec:collapse} and~\ref{sec:sum} we show that, for $n$
sufficiently large, it vanishes on every substitution instance of
each identity in at most $\ell$ variables. This proves
Theorem~\ref{main}. In Section~\ref{sec:integral} we construct a
polycyclic group of integral matrices and verify the same two
properties for its identities. We then obtain Theorem~\ref{polycyclic}
by applying Proposition~\ref{common} with $p=2$.

\section{Identities in a bounded number of variables}\label{sec:words}

\subsection{A sufficient condition for nonfinite basability}
Let $F$ be the free group on a countably infinite set of variables
and let $F_d$ be the subgroup generated by the first $d$ variables.
For a group $S$, put
\[
 \Id(S)=\{w\in F\mid S\models w\approx 1\},\qquad
 \Id_d(S)=\Id(S)\cap F_d.
\]
We refer to the elements of $\Id(S)$ as the \emph{laws} of $S$.
We shall use the following observation.

\begin{lemma}\label{sep}
Let $S$ be a group, $w\in\Id_d(S)$ and
$\chi:\Id_d(S)\to (k,+)$ a homomorphism to the additive group of
a field. Suppose that $\chi(w)\ne0$ and that $\chi(\theta f)=0$
for every $f\in\Id_\ell(S)$ and every homomorphism $\theta:F_\ell\to F_d$.
Then the identity $w\approx1$ does not follow from the identities
of $S$ in at most $\ell$ variables.
\end{lemma}
\begin{proof}
Let $N$ be the subgroup of $F_d$ generated by these words $\theta f$.
Conjugating one of them amounts to conjugating all substituted words
simultaneously, so $N$ is normal. Since $N\subseteq\ker\chi$, we have
$w\notin N$. Every tuple in $F_d/N$ lifts to a tuple of words. Thus
$F_d/N$ satisfies every identity of $S$ in at most $\ell$ variables.
On the other hand, $w\approx1$ fails at the images of the free
generators, as required.
\end{proof}

\subsection{An integral Lie polynomial}
We first construct a multilinear Lie polynomial which will be used
in defining the words $f_n$. For elements $u,v$ of an associative
algebra we write $[u,v]=uv-vu$.

Let $p$ be a prime. We index the letters $Y_s$ by the elements of
$\F_p$, represented by $0,\ldots,p-1$.
Let $P_b$ be the sum of all right-nested Lie brackets in these
$p$ distinct letters ending in $Y_b$, once for each ordering of
the other letters. Set
\[
                     L=(P_0-P_1)/p .
\]
\begin{lemma}\label{lie}
$L$ is an integral linear combination of multilinear Lie brackets.
If $\lambda_b$ is the coefficient in $L$ of the word
$Y_bY_{b+1}\cdots Y_{b+p-1}$, then
\[
          \sum_b\lambda_b=0,\qquad
          \sum_b b\lambda_b=1\pmod p .
\]
\end{lemma}
\begin{proof}
Consider a word in which each of the $p$ letters occurs once
and exactly $r$ letters follow $Y_b$. Its coefficient in $P_b$ is
$c_r=(-1)^r\binom{p-1}{r}$. Indeed, the letters to the right of
$Y_b$ occur in reverse order in the bracket, and the two lists
of letters can be interleaved in $\binom{p-1}{r}$ ways.
All $c_r$ are $1$ modulo $p$. The associative coefficients of
$L$ are therefore integers. By antisymmetry and
$[[A,B],C]=[A,[B,C]]-[B,[A,C]]$, any multilinear Lie expression
is a sum of right-nested brackets with a prescribed last letter.
Indeed, in a bracket $[U,V]$ we may assume that the prescribed
letter occurs in $V$. Repeated application of the above equality
reduces the length of the left factor until it is a single letter.
We then argue by induction on the length of the right factor. Each such bracket
has a unique associative term ending in that letter, with coefficient
one, and these terms differ for different brackets.
Thus the expansion of $L$ in this family has integer coefficients.

Let $a_b$ be the coefficient of the displayed cyclic word in $P_0$.
The corresponding coefficient in $P_1$ is $a_{b-1}$ by shifting all
labels. Hence $\lambda_b=(a_b-a_{b-1})/p$ and
$\sum_b\lambda_b=0$. Since $\sum_b a_b=\sum_{r=0}^{p-1}c_r=0$,
we obtain
\[
 \sum_{b=0}^{p-1}b\lambda_b=
 \frac{p a_{p-1}-\sum_{b=0}^{p-1}a_b}{p}
 =a_{p-1}\equiv1\pmod p. \qedhere
\]
\end{proof}

\subsection{A sequence of group words}
For elements $g,h$ of a group, we put
\[
 [g,h]=ghg^{-1}h^{-1},\qquad {}^g h=ghg^{-1}.
\]
Write $L$ as a linear combination of right-nested brackets ending
in $Y_0$. Replace each bracket by the corresponding group
commutator raised to the power given by its coefficient. Denote
by $\mathcal L$ the product of these powers taken in lexicographic
order of the lists of indices.
Let $m=4$ if $p=2$ and $m=p$ otherwise. For each even $n\ge2$
use the variables $x_1,\ldots,x_n,t,r,s$. Put
\begin{equation}\label{words}
\begin{split}
 a&=\prod_{j=1}^{n/2}[x_{2j-1},x_{2j}],\qquad b=[t^m,a],\\
 w&=[r^m,s^m],\qquad v=[b,w],\\
 f_n&=\mathcal L(v,{}^a v,{}^{a^2}v,\ldots,{}^{a^{p-1}}v).
\end{split}
\end{equation}

\section{A matrix group over an infinite field}\label{sec:groups}

Let $K$ be an infinite field. In this section we construct a matrix group
$G(K)$ satisfying the identities $f_n\approx1$ for all even $n\ge2$.
For the time being we impose no restriction on the characteristic of $K$.

\subsection{A group of monomial matrices}
Consider the following permutations of $\F_p^2$.
For $(i,j)\in\F_p^2$, put
\[
 e(i,j)=(i+1,j),\quad d(i,j)=(i,j+i),\quad z(i,j)=(i,j+1).
\]
The group $\Gamma=\langle d,e\rangle$ consists of the permutations
$(i,j)\mapsto(i+B,j+D i+C)$, with $B,D,C\in\F_p$.
We have $[d,e]=z$ and $\Gamma'=\langle z\rangle$ is central of
order $p$. The exponent of $\Gamma$ is $m$. In fact the $a$th iterate adds $aB$ to $i$ and
$a(Di+C)+\binom{a}{2}DB$ to $j$.

Let $V$ be a vector space over $K$ with basis
$\{e_{ij}\mid i,j\in\F_p\}$. Denote by $T$ the group of diagonal
matrices $(t_{ij})$ on $V$ such that $\prod_j t_{ij}=1$ for
each $i$. Clearly, $\Gamma$ normalizes $T$. Put $c=p-1$ and let
$D_0$ be a vector space over $K$ with basis $\{d_b\mid b\in\F_p\}$.
We put
\[
 Q=(T^c\rtimes\Gamma)\times(K^*)^p,\qquad
 W=V^{\otimes c}\otimes D_0 .
\]
Write $D(t)$ for the diagonal matrix with entries $t_{ij}$ and
$P_\gamma$ for the permutation matrix of $\gamma$. A group element
acts in copy $a$ of $V$ by $D(t^{(a)})P_\gamma$,
the permutation first, with the same $\gamma$ in all copies.
The last factor acts on $D_0$ by independent diagonal scalars.
We call the indices of the $d_b$ \emph{tags}. We shall use them to
distinguish the exponent sums in different factors of a tensor. Let $Q_0=T^c\rtimes
\Gamma$ and let $\rho$ denote the indicated action of $Q$.

Denote by $\tau$ the cyclic permutation of the factors of
$W^{\otimes p}$ for which the new factor in position $s$ is the
old one in position $s+1$. We call a basis tensor \emph{balanced}
if, in each of the $c$ copies of $V$, its $p$ labels have the same
first coordinate and pairwise distinct second coordinates. The
common first coordinate may depend on the copy.

Let $\mathcal Y$ be the vector space with basis the orbits of the
balanced tensors under the simultaneous action of $\Gamma$. The
ordered list of tags is retained in each orbit. Define $\beta$
by sending a balanced tensor to its orbit and every other basis
tensor to zero. Thus
$\beta:W^{\otimes p}\to\mathcal Y$ commutes with cyclic shift (which also
acts on $\mathcal Y$) and is invariant under the diagonal action of $Q_0$.
Indeed every torus multiplier on a balanced tensor is one. The tag
scalars multiply each orbit by a scalar, so $\ker\beta$ is
$Q$-stable.

\subsection{The construction of \texorpdfstring{$G(K)$}{G(K)}}
We shall use two truncated tensor algebras.
For a vector space $B$ put
\[
 \TT(B)=K\oplus B\oplus\cdots\oplus B^{\otimes p}
\]
with concatenation truncated above degree $p$ and augmentation
ideal $\TT_+(B)$. Any subspace $J$ in the last degree is an ideal.
Write $U(B,J)=1+(\TT_+(B)/J)$, with multiplication in the quotient
algebra. Inverses are given by the finite geometric series.
For the auxiliary action let $W_1,\ldots,W_p$ be copies of $W$ and set
\[
 A=\TT_+(W_1)\oplus W_2\oplus\cdots\oplus W_p.
\]
The first coordinate of $Q^p$ acts on every tensor power of $W_1$
by its diagonal action, and coordinate $j>1$ acts on $W_j$.
In forming the tensor algebra on $A$, every vector of $A$ has
degree one, including vectors from higher powers of $W_1$. Define
\begin{equation}\label{construction}
 G(K)=\big(U(W,\ker\beta)\rtimes Q\big)\times
 \big(U(A,(1-\tau)A^{\otimes p})\rtimes Q^p\big).
\end{equation}
Here in the second factor $\tau$ rotates the $p$ copies of $A$.
The two actions on the quotient algebras are well defined.
Use the convention $(u,q)(u',q')=(u\,{}^qu',qq')$.

To realize $G(K)$ as a matrix group over $K$, let each pair $(u,q)$ act on
the corresponding unital quotient algebra by $x\mapsto u\,q(x)$.
Adjoin a faithful representation of the acting group as a diagonal
block. For $Q$ take the direct sum of the $c$ natural monomial
representations and the tag representation, and for $Q^p$ take one
such sum for each coordinate. The extra block determines $q$, and
evaluation at $1$ recovers $u$. All the spaces involved are
finite-dimensional.

\begin{lemma}\label{law}
For each even integer $n\ge2$, the group $G(K)$ satisfies the
identity $f_n\approx1$.
\end{lemma}
\begin{proof}
In $Q$, $m$th powers lie in the abelian diagonal subgroup. Thus
$w$ and $v$ are laws of $Q$, and also of $Q^p$. In either algebra
group the $p$-fold commutators on inputs in $1+\TT_+$ have value
$1$ plus the corresponding Lie brackets of their degree-one
coordinates. This follows by induction from
$[1+u,1+v]-1=(uv-vu)(1+u)^{-1}(1+v)^{-1}$.
Each outermost Lie bracket is a sum of differences $XY-YX$,
where the degrees of $X$ and $Y$ add to $p$. For pure tensors, $XY$ and
$YX$ are cyclic rotations of one another, so each difference lies in
the image of $1-\tau$. Hence $f_n$ vanishes in the second factor.

In the first factor let $q$ denote the $Q$-component of $a$. Its
tags are trivial and its permutation is $z^h$. If $h=0$, $b$ also
has trivial acting component. Then $v$ starts in degree at least
two and the $p$-fold bracket vanishes. If $h\ne0$, $q^p=1$ since
the permutation traverses each block and the diagonal entries in a
block have product one. Write $u$ for the degree-one part of $v$.
Conjugation by the algebra group has no effect on this part.
We must check
\[
              \beta L(u,qu,\ldots,q^{p-1}u)=0 .
\]
Applying $q$ to all slots sends the evaluation of $P_0$ to that of
$P_1$, so their images under $\beta$ agree. To justify cancellation
of $p$ even in characteristic $p$, first do this calculation in the
Laurent polynomial ring over $\Z$ on the independent diagonal entries
of $q$ (the last in each block is the inverse product) with polynomial
variables for $u$. Both $q^p=1$ and $\beta q^{\otimes p}=\beta$ hold
there. The free module of orbit symbols over this ring is torsion-free,
so $p\beta L=0$ implies $\beta L=0$. Specialization proves the identity.
\end{proof}

\subsection{Change of field}
Let $k$ be an algebraic closure of $\F_p$. We claim that if $K$
is an infinite field of characteristic zero or $p$, then
\begin{equation}\label{transfer}
                         \Id(G(K))\subseteq\Id(G(k)).
\end{equation}
Indeed, fix the permutation components of all the inputs. Each
coordinate of the value of a word is a polynomial in the algebra
coordinates and a Laurent polynomial in the independent torus
entries, with integer coefficients.
In the first quotient use the orbit symbols, and in the second
use one symbol for each cyclic orbit. These are bases over $\Z$ as
well, with the indicated projections defined integrally. After clearing denominators, the root bound for polynomials in one
variable, applied successively to the independent parameters, shows
that a law on an infinite field gives zero coefficients in that field after
subtracting the identity, and hence also in $k$ under the stated
characteristic hypothesis. The finite permutation components are
independent of the field. This proves \eqref{transfer}.

Consequently, to prove that $f_n\approx1$ does not follow from the
identities of $G(K)$ in at most $\ell$ variables, it suffices to
prove the corresponding assertion for $G(k)$.

\section{Two properties of the identities of \texorpdfstring{$G(k)$}{G(k)}}\label{sec:arbitrary}

We now consider an arbitrary law of $G(k)$. We shall express its
value in terms of the prefixes of the word. The two factors of
$G(k)$ will give different restrictions on the terms of degree $p$.

\subsection{The expansion of a word}
In Sections~\ref{sec:arbitrary}--\ref{sec:sum} the spaces and tensor products are over $k$.
Write $F_\ell$ for the free group on $\ell$ letters $y_i$. For $g\in F_\ell$
let $[g]$ denote the matrix function
$\mathbf q\mapsto\rho(g(\mathbf q))$ on $Q^\ell$.
Let $\M_\ell$ be their linear span and $E_\ell=\bigoplus_{i=1}^\ell\M_\ell e_i$
with formal positions $e_i$. Write
\[
 \mathop{\rm ev}\nolimits_{\mathbf q,u}([g]e_i)=[g](\mathbf q)u_i
                  \quad (u_i\in W).
\]
Varying one vector at a time shows that these evaluations jointly
separate $E_\ell$.
Consequently tensor products of independently chosen evaluations
separate every finite tensor power of $E_\ell$. Indeed on each
finite-dimensional subspace the scalar components of evaluations
span its dual. Each tensor in question lies in the tensor power of
such a subspace.

Fix a spelling $f=y_{i_1}^{\sigma_1}\cdots y_{i_a}^{\sigma_a}$
with $\sigma_j=\pm1$. Use prefix $g_j$ strictly before the letter
if positive and through it if negative. Define $C_d(f)$ to be the
homogeneous component of degree $d$ in the expansion
\begin{equation}\label{prefix}
 1+\sum_{d=1}^p C_d(f)
       =\prod_{j=1}^a (1+[g_j]e_{i_j})^{\sigma_j}.
\end{equation}
We work in the truncated tensor algebra on $E_\ell$ and use the
inverse series for negative letters. Formula~\eqref{prefix}
results by moving the acting coordinates to the right in a semidirect
product. In particular the inverse contributes the inverse series
after transport by the prefix through that letter. Cancellation is
valid since adjacent inverse letters use the same prefix element.
Evaluation of $C_d$ gives the degree-$d$ term on inputs $(1+u_i,q_i)$
before any top quotient.

\subsection{Two conditions on the laws of a group}
We shall also need the next two properties in the proof of
Theorem~\ref{polycyclic}. We therefore formulate them for an arbitrary
group $S$. Put $B=V^{\otimes c}$, so that $W=B\otimes D_0$.
In each condition $\ell$ is an arbitrary positive integer and
$f\in\Id_\ell(S)$.

\smallskip
\noindent\textup{(L)} The word $f$ is a law of $Q$ and
\begin{equation}\label{lift}
                   C_p(f)=(1-\tau)Z,\qquad Z\in E_\ell^{\otimes p}.
\end{equation}
In $U(W,0)\rtimes Q$ its algebra coordinate on inputs
$(1+\eta_i,q_i)$, with $\eta_i\in\TT_+(W)$ and degree-one parts $u_i$,
is exactly
\begin{equation}\label{linear}
               1+\mathop{\rm ev}\nolimits_{\mathbf q,u}^{\otimes p}C_p(f).
\end{equation}

\smallskip
\noindent\textup{(T)} For each source letter $a$, let the $p$ tag
scalars $t_{a,s}$ of $q_a$ satisfy $\prod_s t_{a,s}=1$, with the
$Q_0$ components arbitrary. For arbitrary, independently chosen tuples
$v^s\in B^\ell$, put $u_i^s=v_i^s\otimes d_s$. Then
\begin{equation}\label{tagtest}
 \beta\left(\bigotimes_{s=0}^{p-1}
      \mathop{\rm ev}\nolimits_{\mathbf q,u^s}\right)C_p(f)=0 .
\end{equation}
For $G(k)$ we shall obtain \eqref{tagtest} for arbitrary tag
scalars. The weaker condition stated above will suffice.

\begin{lemma}\label{aux}
The group $G(k)$ satisfies \textup{(L)} and \textup{(T)}.
\end{lemma}
\begin{proof}
Let $f$ be a law of $G(k)$. It is a law of $Q$ by projection.
In the second factor of \eqref{construction}, take inputs supported
in $W_1\oplus\cdots\oplus W_p\subseteq A$. Call the $W_j$ the singleton
summands. In each of them both the acting tuple and the vectors
can be chosen independently.
In degree $p$ apply $N=1+\tau+\cdots+\tau^{p-1}$ before projecting to
the ordered singleton summands. This operation is defined on the
quotient since $N(1-\tau)=0$. It gives every independent evaluation
of $N C_p(f)$, as the same evaluation into the direct sum in all
slots commutes with rotation. Explicitly, if $R$ is the evaluation
into the sum of singleton summands and $P_j$ is the projection onto
singleton $j$, the identity used here is
\[
 (P_1\otimes\cdots\otimes P_p)N_A R^{\otimes p}C_p(f)
       =(P_1R\otimes\cdots\otimes P_pR) N_{E_\ell}C_p(f).
\]
The left side is zero and the $P_jR$ are independently selectable.
Thus $N C_p(f)=0$.
In a basis of $E_\ell$, cyclic orbits of pure basis tensors have size
$p$ or one. On an orbit of size $p$ the sum of coefficients is zero,
so this part is a cyclic difference. The remaining part is a sum
$\sum_a c_a t_a^{\otimes p}$ with distinct basis elements $t_a$.
Evaluate into one singleton summand and project to the symmetric
power. The quotient by cyclic differences maps to this power. Hence
\[
  0=\sum_a c_a\,\mathop{\rm ev}(t_a)^p
    =\left(\mathop{\rm ev}\left(\sum_a c_a^{1/p}t_a\right)\right)^p
                 \quad\text{in }\operatorname{Sym}^p(W).
\]
The field $k$ is perfect and the symmetric algebra is a polynomial
ring. Joint separation gives $c_a=0$ for every $a$. This proves
\eqref{lift} including its diagonal part.

To prove \eqref{linear}, use the diagonal copy of $Q$ in $Q^p$.
View each entire increment $\eta_i$ as a single vector in
$\TT_+(W_1)\subseteq A$. Expand the word before taking the auxiliary
top quotient, and let $R_d\in\TT_+(W_1)^{\otimes d}$ be its degree-$d$
part there. For $1\le d<p$ we have $R_d=0$, since $f$ is a law
and the quotient does not affect these degrees. Concatenating the
$d$ increments in each term of $R_d$ and truncating above degree
$p$ gives precisely the terms of the original evaluation with
$d$ increments. This holds also for inverse letters, by their
geometric series. For $d=p$ only the degree-one part of each
increment can contribute. This proves \eqref{linear} using the raw
tensor $R_p$. We never apply concatenation to a class in the quotient.

It remains to verify \textup{(T)}. In the first factor take
degree-one inputs
$\sum_s v_i^s\otimes d_s$. Project the top coordinate onto the
ordered tags $0,\ldots,p-1$. Every word matrix preserves each
tag space, so this projection gives precisely \eqref{tagtest}.
\end{proof}

\subsection{Cyclic symmetry with independent inputs}
Embed $Q_0^\ell$ in $Q^\ell$ by setting all tag scalars equal to one. Given
$M\in E_\ell^{\otimes p}$, write
\[
 B_M(u^0,\ldots,u^{p-1})=
 \beta\left(\bigotimes_{s=0}^{p-1}
       \mathop{\rm ev}\nolimits_{\mathbf q,u^s}\right)M
 \qquad (u^s\in W^\ell).
\]
Choose $Z$ as in \eqref{lift} and express it as a finite linear
combination of tensors of
$[g_s]e_{i_s}$ with coefficients in $k$. The rows of the integer
array $\nu$ attached to such a tensor are the exponent-sum vectors
of $g_0,\ldots,g_{p-1}$. Identify two arrays if they differ by
adding the same vector to every row. For this fixed expansion, let
$Z_\omega$ be the sum over the class $\omega$. Rotation $\tau$ acts
on these classes by shifting the rows to the left.

\begin{lemma}\label{independent}
Under \textup{(L)} and \textup{(T)}, at unit tag scalars we have
\[
 B_{Z_\omega}=B_{\tau Z_{\tau^{-1}\omega}}\quad\text{for every }\omega,
 \qquad B_Z=B_{\tau Z}.
\]
The only class fixed by rotation consists of the arrays with all
rows equal.
\end{lemma}
\begin{proof}
In \eqref{tagtest} the multiplier of a tensor is
$\prod_{a,s}t_{a,s}^{\nu_{s,a}}$. Eliminating one tag per letter by
the product constraint shows that two multipliers agree precisely
when the arrays have the same class. Distinct Laurent monomials
are independent over the infinite field $k$. Comparing their
coefficients on $Z$ and $\tau Z$ proves the first equality for
ordered tags $0,\ldots,p-1$ with the scalars set to one. Now the
actions on the copies of $B$ are identical. Neither balance nor
the permutation action uses the tags, so we may replace the ordered
tags by any list, including repetitions, and then use multilinearity.
Summing gives the second equality.

If rotation adds a fixed vector to all rows, applying it $p$ times
adds $p$ times that vector. The rows are integral, so the vector is
zero. This proves the last assertion.
\end{proof}

\section{A homomorphism on the group of laws}\label{sec:weight}

In this section and the next two sections, let $S$ be a group
satisfying \textup{(L)} and \textup{(T)}. Suppose also that
$S\models f_n\approx1$ for every even $n\ge2$. Our aim is to
construct a homomorphism $\chi_n:\Id_{n+3}(S)\to(k,+)$ such that
$\chi_n(f_n)\ne0$.

\subsection{Two linear forms}
For $i,j\in\F_p$ put $w_{ij}=e_{ij}^{\otimes c}\otimes d_0$.
On $W^{\otimes p}$ let $\beta_0$ take value one on
\[
             w_{i,b}\otimes w_{i,b+1}\otimes\cdots\otimes w_{i,b+p-1}
                  \quad(i,b\in\F_p)
\]
and zero on all other basis tensors. This is one orbit coordinate
of $\beta$ and is invariant under rotation. Let $\beta_*$ take value
$b$ on these tensors and zero elsewhere. Then
\begin{equation}\label{weighted}
                    \beta_*(1-\tau)=-\beta_0 .
\end{equation}
Indeed the first position increases by one under left rotation.
The functional $\beta_*$ is applied before quotienting.

\subsection{The choice of the substitutions}\label{assignments}
For a given even $n$ vary $\eps\in\F_p^n$ on the slice $\eps_2=1$.
Give $x_a$ the permutation $e^{\eps_a}d^{\gamma_a}$ where
$\gamma_1=1$ and the other $\gamma_a$ are zero. Use arbitrary
diagonal entries $X_{a,i,j}$ in the first torus, subject to
$\prod_j X_{a,i,j}=1$. The other torus copies are trivial.
To each of $t,r,s$ assign the trivial permutation and the same
diagonal matrix in the first copy. Its entries at $(0,0)$ and
$(0,-1)$ are $Y$ and $Y^{-1}$, respectively, and all its other
entries are one. Take all tag scalars equal to one.
Use $U(W,0)\rtimes Q$ with algebra component $1+w_{00}$ at $r$ and
$1$ elsewhere. The variable entries are Laurent indeterminates,
or equivalently one may evaluate on all nonzero field values.

Write $\mathcal O=\Z[\zeta]$ with $\zeta$ a primitive complex
$p$th root of unity. This only encodes \emph{integer exponents}.
Write $m_{a,i,j}$ for the exponent of $X_{a,i,j}$ in a Laurent
monomial. For each block $(a,i)$ set
$D_{a,i}=\sum_j m_{a,i,j}\zeta^j$ in $\mathcal O$.
In view of $\prod_j X_{a,i,j}=1$, two exponent arrays give the
same monomial in the $X$-variables if and only if their difference
is constant in $j$ on each block. This is also
the criterion for equality of their $D_{a,i}$, since the minimal
polynomial of $\zeta$ is $1+Z+\cdots+Z^{p-1}$. We use
\[
 \mathcal O/p\mathcal O=\F_p[\pi]/(\pi^{p-1}),\qquad \pi=\zeta-1.
\]
Let $\aug$ and $\topc$ denote the coefficients of $1$ and of
$\pi^{p-2}$ in this residue ring. They coincide when $p=2$.
Define the moment of the monomial by
\begin{equation}\label{moment}
                       M_a=\sum_{i\in\F_p} i\,\topc(D_{a,i})
                                  \quad(1\le a\le n).
\end{equation}

\subsection{The definition of \texorpdfstring{$\chi_n$}{the homomorphism}}
Let $f\in\Id_{n+3}(S)$ and denote by $C_\eps(f)$ the degree-$p$ component
of its value in $U(W,0)\rtimes Q$ at the above substitution. By \textup{(L)} the acting
component is one and all lower positive degrees vanish. Put
$J_0=p(4m-1)$. Regard $\beta_* C_\eps(f)$ as a Laurent polynomial
in the independent $X$-variables with coefficients in $k[Y,Y^{-1}]$.
Add the coefficients of all monomials for which
\begin{equation}\label{filters}
                       M=(1,0,\ldots,0).
\end{equation}
Substitute $Y=1+u$ and take the coefficient of $u^{J_0}$ in
$k[u]/(u^{J_0+1})$. Negative powers cause no difficulty since
$1+u$ is a unit. Sum over $\eps_2=1$ to obtain $\chi_n(f)\in k$.
The unquotiented values multiply by adding their top coordinates.
All the operations above are linear, giving a homomorphism
\[
                 \chi_n:\Id_{n+3}(S)\longrightarrow(k,+).
\]

\begin{lemma}\label{high}
$\chi_n(f_n)=(-1)^p\ne0$.
\end{lemma}
\begin{proof}
The permutation of $a$ in \eqref{words} is $z$ because its central
shift is $\sum_j(\gamma_{2j-1}\eps_{2j}-\gamma_{2j}\eps_{2j-1})=1$.
For a word $g$ let $D(g)$ be its degree-one coordinate at the
specified inputs and let $[g]$ be its evaluated action on $W$.
We have $D(v)=U w_{00}$, where
\[
             U=(Y^{2m}-1)(1-Y^m)\sum_{j=0}^{m-1} Y^j .
\]
Indeed $w$ has degree-one component
$(1-[s]^m)\sum_j[r]^j w_{00}$, by the degree-one rule
$D(gh)=D(g)+[g]D(h)$ and commutation of the acting $m$th powers.
Bracketing with $b$ multiplies this by $[b]-1$ since $w$ acts
trivially. Conjugation by $a$ shifts the inverse $t^m$ diagonal
by one, giving the factor $Y^{2m}$ at $(0,0)$.

Put $[a]^j w_{00}=m_j w_{0j}$. The degree-$p$ tensor for $f_n$ is
\[
               U^p\left(\prod_{j=0}^{p-1}m_j\right)
                         L(w_{00},w_{01},\ldots,w_{0,p-1}).
\]
Lemma~\ref{lie} gives $\beta_* L(w_{00},w_{01},\ldots,w_{0,p-1})=1$.
The polynomial $U^p$ has degree $J_0$ and leading coefficient
$(-1)^p$. This is also its coefficient at $u^{J_0}$ after replacing
$Y$ by $1+u$. The $m_j$ involve only the $X$-variables.

Let $G$ be the vector of exponents of $m_1$. Starting the same word
one position later multiplies its exponent vector by $\zeta$,
as every permutation commutes with $z$. Hence the exponent vector
of $\prod_j m_j$ is $D=H G$, where
\begin{equation}\label{H}
 H=\sum_{j=0}^{p-1}\sum_{b=0}^{j-1}\zeta^b,\qquad
               H\bmod p=\pi^{p-2}.
\end{equation}
For the last equality first divide the polynomial
$1+Z+\cdots+Z^{p-1}-p$ by $Z-1$ in $\Z[Z]$, then reduce and
substitute. Thus $\topc(D_{a,i})=\aug(G_{a,i})$.
For a commutator $[x_u,x_v]$, reading from right to left visits
blocks $0,-\eps_v,-\eps_v-\eps_u,-\eps_u,0$.
An inverse contributes negatively at the incoming block and a
positive letter positively at the outgoing block. Other commutators
change only the position within a block. It follows that
\[
             M=(\eps_2,-\eps_1,\eps_4,-\eps_3,\ldots,
                                      \eps_n,-\eps_{n-1}).
\]
Exactly one choice, $\eps=(0,1,0,\ldots,0)$, survives.
The resulting coefficient sum is $(-1)^p$, in particular nonzero.
\end{proof}

\section{The effect of word substitutions}\label{sec:collapse}
Let $f\in\Id_\ell(S)$ and let $\theta:F_\ell\to F_{n+3}$ be a
homomorphism. Put $h_i=\theta(y_i)$ for $1\le i\le\ell$. We shall
show that $\chi_n(\theta f)=0$ whenever $n$ is sufficiently large
in terms of $p$ and $\ell$. The point is that the bound on $n$
must be independent of the words $h_i$.

At the substitution of Subsection~\ref{assignments}, let $q_i$ and $u_i$ be the
acting component and the degree-one component, respectively, of the
value of $h_i$. Put $\mathbf q=(q_1,\ldots,q_\ell)$ and
$u=(u_1,\ldots,u_\ell)$. By
\eqref{lift}, \eqref{linear} and \eqref{weighted} we have
\begin{equation}\label{lowpoly}
 \beta_* C_\eps(\theta f)
       =-\beta_0\left(\mathop{\rm ev}\nolimits_{\mathbf q,u}^{\otimes p}Z\right).
\end{equation}
Here $Z$ is chosen for $f$ as in \eqref{lift}. Since all tag
scalars in $\mathbf q$ are one, we may apply Lemma~\ref{independent}.

\subsection{Rotation of the inputs and of the exponent sums}
Each $u_i$ is a sum of signed terms $[h]w_{00}$ for prefixes $h$
at occurrences of $r^{\pm1}$ in $h_i$. Split $u\in W^\ell$ into
a sum of tuples supported on one variable and one occurrence each.
The multilinear expansion of the right side of \eqref{lowpoly}
is invariant under cyclic rotation of the choices in its $p$ slots,
by Lemma~\ref{independent} and rotation invariance of $\beta_0$.
Indeed, writing $F_M$ for the $\beta_0$ coordinate of $B_M$,
we have
\[
 F_Z(u^0,\ldots,u^{p-1})=F_{\tau Z}(u^0,\ldots,u^{p-1})
             =F_Z(u^{p-1},u^0,\ldots,u^{p-2}).
\]
We regard different occurrences as distinct even when the
corresponding prefixes have the same value. Since $p$ is prime,
each nonconstant choice has $p$ cyclic shifts. Their contributions
sum to zero in $k$.

It therefore suffices to consider a single occurrence, with prefix
$h$, chosen in all $p$ positions. The sign is then fixed. In the
corresponding terms of $Z$ the source index is the same in all
positions. Omitting this index, we obtain a finite linear combination
of lists $(g_0,\ldots,g_{p-1})$ of words.

Next group the terms by the exponent classes $\omega$ in
Lemma~\ref{independent}. For the repeated input and the coordinate
$\beta_0$, that lemma equates the value of a class to that of
its inverse rotation. Hence orbits of length $p$ cancel again.
In every remaining list the $g_s$ have equal exponent sums.
Replace each $g_s$ by $g_0^{-1}g_s$ within that list. Apply the same left
multiplier $g_0^{-1}$ to its rotation. At unit tag scalars this
preserves both $\beta$-images by $Q_0$-invariance. Restricting to the
chosen source index is legitimate by setting all other vector inputs
to zero. Thus we obtain a finite linear combination
\begin{equation}\label{wordlists}
               \sum_{\mathbf g} c_{\mathbf g}
                         (g_0,\ldots,g_{p-1}),\qquad g_s\in F_\ell',
\end{equation}
having equal $\beta$-images before and after rotation for all
ordered vector inputs and every source tuple in $Q_0^\ell$.
We emphasize that this equality holds for arbitrary values of
the source variables, before the substitution $\theta$ is made.

\subsection{Recovering the exponent classes}
To compare the remaining terms we use all $p-1$ torus copies. Fix the finite permutation components of the $\ell$ source
letters, leaving all their torus entries independent. Fix a common
input block $i$. Any $g_s\in F_\ell'$ has permutation $z^{c_s}$.
Define $G_s\in\mathcal O^{\ell\times p}$ by the exponent vector of
the monomial multiplier of $g_s$ on $e_{i0}$ in a single copy of
$V$. Thus the component $(a,b)$ refers to source letter $a$ and
torus block $b$. On $e_{ij}$ the exponent vector is $\zeta^j G_s$
and the output position is $j+c_s$. These formulas are identical
in all copies, with disjoint sets of torus variables.

Only lists with $c_s=c_0+s$ can contribute at repeated inputs
$w_{ij}$ under $\beta_0$. On these lists form classes by
\begin{equation}\label{equiv}
 \mathbf G'\sim\mathbf G
      \quad\Longleftrightarrow\quad G'_s-G_s=\zeta^s H_0
          \text{ for every }s,\quad H_0\in\mathcal O^{\ell\times p}.
\end{equation}
The starting shift $c_0$ is unrestricted. Close the finite list
of terms under rotations, assigning zero coefficients where needed.
Rotation is well defined
on classes, and the vector $D=\sum_s G_s$ is constant on a class
and on its rotations.

\begin{lemma}\label{classes}
The sum of the coefficients in \eqref{wordlists} in any such class
equals the sum in its rotated class. Only rotation-fixed classes
contribute to the $\beta_0$-coordinate at repeated inputs $w_{ij}$,
including after substitution
of torus monomials with the finite permutation components fixed.
For each fixed class,
\begin{equation}\label{fixed}
\begin{aligned}
 D&=pG_0+H(G_1-G_0), &D\bmod p&=\pi^{p-2}C,\\
 C_{a,b}&=\aug((G_1-G_0)_{a,b}), &\sum_b C_{a,b}&=0,
\end{aligned}
\end{equation}
where $H$ is as in \eqref{H} and $C$ on the right is over $\F_p$.
\end{lemma}
\begin{proof}
Compare the expansion in \eqref{wordlists} with the expansion
obtained by rotating each word list to the left. We keep the inputs
in their original slots on both sides. In slot $s$ use the vector
\[
             \left(\bigotimes_{d=1}^{p-1} e_{i,(d-1)s}\right)
                         \otimes d_0 .
\]
Project onto the orbit whose entry in copy $d$ and slot $s$ is
$e_{i,ds}$, with tag zero.
This is balanced because $d\ne0$. Membership in the orbit is
equivalent to $c_s=c_0+s$ since each permutation fixing the block
$i$ acts there by a common shift and $z$ supplies any such shift.
In copy $d$ the exponent vector for this test is
\[
                      \sum_s\zeta^{(d-1)s}G_s.
\]
These $p-1$ vectors together distinguish exactly the classes
in \eqref{equiv}. Indeed for the difference of two lists let
$A_s=\zeta^{-s}(G'_s-G_s)$. Equality means
$\sum_s\zeta^{ds} A_s=0$ for $d=1,\ldots,p-1$.
Fourier inversion over $\Q(\zeta)$ gives constant $A_s$, and the
common value is integral as it is $A_0$. Conversely a constant
gives equality. Fourier inversion here compares integer exponent
lists. We can compare coefficients in $k$ since the copies have
disjoint variable sets and distinct Laurent monomials are linearly
independent as functions on an infinite field. The coefficient of the monomial
for a class $\mathcal C$ on the rotated side is precisely the
coefficient sum for $\tau^{-1}\mathcal C$ on the original side.
This proves the assertion about class sums for every $p$, including
$p=2$.

At a repeated input $w_{ij}$ the multiplier in each copy is given
by $\zeta^jD$. The orbit coordinate is one on the output labels.
Consequently every nonfixed orbit of classes cancels by its length
$p$, still after any common specialization of the source entries.
On a fixed class we have $G_{s+1}-G_s=\zeta^s(G_1-G_0)$, by
\eqref{equiv}. Summing the resulting partial sums gives
\eqref{fixed} by \eqref{H}. Changing a representative adds $(\zeta-1)H_0$ to $G_1-G_0$,
which does not change its augmentation.
Finally, summing the augmentations over
blocks counts the exponent sum of the indicated source letter modulo
$p$. Each $g_s$ has zero exponent sums, proving the last assertion.
\end{proof}

\subsection{Effect of a substitution on exponents}
For each fixed $\eps$, all the finite permutations are determined.
The common prefix in \eqref{lowpoly} has $[h]w_{00}=m_h w_{ij}$
for some monomial $m_h$. Its contribution $m_h^p$ has all exponents
divisible by $p$, so makes no change to \eqref{moment}. We keep
its full $Y$-exponent for the final coefficient extraction.

Let $T_{u a}$ be the exponent sum of $x_u$ in $h_a$ modulo $p$.
For the acting element of $h_a$, write $H_{a,b;u,k'}\in\mathcal O$
for the exponent vector component at target letter $x_u$ and block
$k'$ of its first torus diagonal entry at $(b,0)$. This is the
diagonal \emph{after} the permutation, so its input label is
the inverse permutation applied to $(b,0)$. At $(b,j)$ the
corresponding component is $\zeta^j H_{a,b;u,k'}$.
There is a number $\alpha_{a,u}$, independent of $b$, such that
\begin{equation}\label{affine}
    \sum_{k'} k'\aug(H_{a,b;u,k'})
                       = b T_{u a}+\alpha_{a,u}.
\end{equation}
Indeed start at the unique input for the output label $(b,0)$ and read
$h_a$ from right to left. At every step the block index is $b$
plus an offset independent of $b$. Each occurrence of $x_u$ adds
its outgoing index and each inverse subtracts its incoming index.
The second coordinate disappears under augmentation. This proves
the formula even though the offsets can depend on the whole word
and on $\eps$.

At a fixed input $w_{ij}$, the vector $D$ determines the multiplier of
the word list, apart from the separate factor $m_h^p$. This includes
the exponent of $Y$. Two representatives of an exponent
in a source block differ by a constant vector. After substitution
the ratio of the corresponding monomials is a power of the product
of the diagonal entries in that block. This product is one because each $h_a$ has
its diagonal part in the product-one torus. Hence the representatives
give the same Laurent monomial in \emph{all} target variables.
The shift formula for $H_{a,b;u,k'}$ is needed only to calculate
the $X$-exponents.

Under substitution the contribution of $D$ to the exponent at
$(u,k')$ becomes
\[
             \zeta^j\sum_{a,b} D_{a,b}\, H_{a,b;u,k'} .
\]
The formula for composition of monomial exponents follows because
shifting a source position by one shifts the target positions by one. The other
torus copies give no $X$-variables. Since
$\pi^{p-2}y=\pi^{p-2}\aug(y)$ modulo $p$ and $\aug(\zeta^j)=1$,
\eqref{fixed} and \eqref{affine} give
\begin{equation}\label{collapse}
                 M_u=\sum_a T_{u a}\sum_b b C_{a,b}.
\end{equation}
In particular all dependence on the offsets $\alpha_{a,u}$ has
cancelled. For each selected class, the entries $C_{a,b}$ are fixed once
the source permutations and the input block are fixed. No bound on the lengths
or the supports of the $h_a$ has been used.

\section{Proof of Theorem~\ref{main}}\label{sec:sum}

We are now in a position to apply Lemma~\ref{sep}. We first give a
bound on $n$ which works for all the homomorphisms $\theta$ of the
preceding section. Recall that $J_0=p(4m-1)$.

\subsection{Summation over an affine space}
\begin{lemma}\label{bound}
Let $f\in\Id_\ell(S)$ and let $\theta:F_\ell\to F_{n+3}$ be a
homomorphism. Then $\chi_n(\theta f)=0$ whenever
\begin{equation}\label{size}
                n-1>2(\ell+1)+2J_0.
\end{equation}
\end{lemma}
\begin{proof}
As in Section~\ref{sec:collapse}, fix an occurrence with prefix
$h$ contributing to \eqref{lowpoly}. Partition the set of all $\eps$
with $\eps_2=1$ according to the permutations of $h_1,\ldots,h_\ell$
and $h$. These give at most $2(\ell+1)$ affine
linear conditions. Indeed composition of two permutations with
parameters $(B,D,C)$ and $(B',D',C')$ gives
$(B+B',D+D',C+C'+D B')$. The $D$ components are fixed and
the $B,C$ components are affine in $\eps$ for generators, inverses
and all products. Each nonempty part is therefore an affine space
of dimension at least $n-1-2(\ell+1)$.

On any one part the selection of classes in Lemma~\ref{classes}
is fixed, and so are the moments by \eqref{collapse}. For each
surviving class take one representative and multiply by the class
coefficient. This is valid for the entire Laurent monomial by the
equality of $D$ on the class. If distinct classes give the same
monomial, linearity allows summing their contributions separately.

For a representative the $Y$-exponent $E$ is a sum of signed
indicators of visits to specified pairs of indices.
In fact the multiplier is the product of the multipliers of the
ordered words $\theta(g_s)h$ on $w_{00}$, so this follows letter
by letter, with the inverse diagonal read at the incoming index.
At every visit both indices are affine functions of $\eps$ as just
proved. Each indicator has a polynomial representative of degree
at most $2(p-1)$ over $\F_p$, using $1-(x-b)^{p-1}$ for equality
to $b$. Write $E=\sum_j\sigma_j I_j$ with $\sigma_j=\pm1$.
In $k[u]/(u^{J_0+1})$ the coefficient to be summed is
\[
 [u^{J_0}](1+u)^E=[u^{J_0}]\prod_j
          \left(1+I_j\big((1+u)^{\sigma_j}-1\big)\right).
\]
Each selected nonconstant factor contributes at least one power of
$u$. Hence the coefficient has degree at most $2J_0(p-1)$ after any
affine parametrization of the part, independently of all word lengths.

A polynomial in $D'$ variables of total degree strictly below
$D'(p-1)$ sums to zero over $\F_p^{D'}$ in $k$. Indeed every
monomial has a variable of exponent less than $p-1$, including
possibly exponent zero, and the sum in that variable vanishes.
Condition \eqref{size} ensures this strict inequality. Every
representative consequently contributes zero on each part.
Summing over the parts, repeated choices and surviving classes proves the lemma.
\end{proof}

\subsection{The separation argument}
\begin{proposition}\label{common}
Let $S$ be a group satisfying \textup{(L)} and \textup{(T)}.
If $S\models f_n\approx1$ for every even $n\ge2$, then $S$
is nonfinitely based.
\end{proposition}
\begin{proof}
Suppose that $S$ admits a finite equational basis. Choose a
positive integer $\ell$ such that each identity in this basis
involves at most $\ell$ variables. Take an even $n$ satisfying
\eqref{size}. By Lemmas~\ref{high} and~\ref{bound}, we may apply
Lemma~\ref{sep} with $d=n+3$, $w=f_n$, and $\chi=\chi_n$. Thus
$f_n\approx1$ does not follow from the given basis, a contradiction.
\end{proof}

\begin{proof}[Proof of Theorem~\ref{main}]
If $K$ is finite, then $\GL_d(K)$ is finite for each $d\ge1$.
Every subgroup of $\GL_d(K)$ is therefore finitely based by the
theorem of Oates and Powell~\cite{OP}.

Conversely, suppose that $K$ is infinite. Take $p=\operatorname{char}K$
in positive characteristic and $p=2$ in characteristic zero.
Consider the matrix group $G(K)$ defined in \eqref{construction}.
By \eqref{transfer} every law of $G(K)$ is a law of $G(k)$,
so Lemma~\ref{aux} gives \textup{(L)} and \textup{(T)} for $G(K)$.
Lemma~\ref{law} and Proposition~\ref{common} complete the proof.
\end{proof}

\section{Proof of Theorem~\ref{polycyclic}}\label{sec:integral}

We now put $p=2$. We shall construct a polycyclic subgroup
$\mathcal D$ of $\GL_{20}(\Z)$ and apply Proposition~\ref{common}
to $\mathcal D$. The two direct factors of $\mathcal D$ will be
used to verify \textup{(T)} and \textup{(L)}, respectively.

\subsection{The four weights}
Give $e_{00},e_{10},e_{01},e_{11}$ the formal labels
$+1,+2,-1,-2$, respectively.
Then $\Gamma$ acts as the signed
permutation group on two coordinates. In fact $d$ interchanges $+2$
and $-2$, $e$ exchanges the two pairs without changing signs,
and $z$ interchanges opposite weights. Write $J=P_z$. The matrices
of $Q_0$ on this space are
\[
 R=\operatorname{diag}(t_1,t_2,t_1^{-1},t_2^{-1})P_g,
 \qquad g\in\Gamma.
\]
They satisfy $R^tJR=J$. On prescribed tags the balanced pairs form
a single orbit, consisting of the ordered pairs of opposite weights.
Thus the corresponding coordinate of $\beta$ is $(x,y)\mapsto x^tJy$.
On $W$ the word matrices are block diagonal with two blocks, one
for each tag. A generator acts in these blocks by independent
scalar multiples of the same $R$.

\subsection{The construction of \texorpdfstring{$\mathcal D$}{D}}
Put $E=\mathbb Q(\sqrt2)$ and $\mathcal R=\Z[\sqrt2]$.
Write $\bar x$ for field conjugation. Use $\xi=3+2\sqrt2$,
so $\bar\xi=\xi^{-1}$. Let $R$ range over the following integer
matrices of size four on the lattice $\mathcal R^2$. Apply a
permutation of the two coordinates and conjugation in selected
coordinates, then multiply the two output coordinates by independent
powers of $\xi$. These matrices form a group since conjugation
inverts the powers. In a fixed split basis over $E$ their matrices
have the displayed form with $t_1,t_2\in\langle\xi\rangle$ and $g\in\Gamma$.
Indeed the map $(x,y)\mapsto(x,y,\bar x,\bar y)$ on the integral
lattice gives an invertible change of coordinates after extending
scalars to $E$. On each coordinate the two rows of the change
of basis are $(1,\sqrt2)$ and $(1,-\sqrt2)$.
Let $C$ range independently over multiplication
matrices for $\lambda^{-1}$ on $\mathcal R$, where $\lambda\in\langle\xi\rangle$.
In the corresponding split basis they are
$\operatorname{diag}(\lambda^{-1},\lambda)$.

For a list of block sizes $\mathbf b$ let $U_{\mathbf b}(\Z)$ be
the full upper block unitriangular group with these sizes. Define
$D_i$ to consist of the matrices $U D$ with
$U\in U_{\mathbf b}(\Z)$ and $D$ as indicated below. The parameters
of the two factors are independent.
\[
\begin{array}{c|c|c}
 &\mathbf b&D\\ \hline
 D_1&(2,4,2)&\operatorname{diag}(C,R,C)\\
 D_2&(4,8)&\operatorname{diag}(R,C\otimes (R')^{-t})
\end{array}
\]
Here $R'$ is an independent copy of $R$. The block diagonal
matrices and their inverses preserve the integral lattices. Each
acting group is the image of a group with a finite-rank free
abelian normal subgroup and finite $2$-group quotient. It is
therefore polycyclic. The unitriangular kernels are nilpotent and
generated by the finitely many elementary transvections with entry
one in the allowed blocks. Hence they too are polycyclic. Taking the block diagonal
direct product gives the polycyclic group
\[
        \mathcal D=D_1\times D_2\leqslant\GL_{20}(\Z).
\]

\begin{lemma}\label{intlaw}
For each even integer $n\ge2$, the group $\mathcal D$ satisfies the
identity $f_n\approx1$.
\end{lemma}
\begin{proof}
For $p=2$ we have $L=[Y_1,Y_0]$, so $f_n$ is the inverse
of $[v,{}^a v]$. Fourth powers of the block diagonal matrices
commute, so $w$ and $v$ are unitriangular. In $D_2$ the unitriangular
subgroup is abelian, so $v$ commutes with its conjugate by $a$. In $D_1$ the diagonal part of $a$ is
$\operatorname{diag}(I,R_a,I)$, since the outer blocks belong to
an abelian group. The permutation of $R_a$ lies in $\Gamma'=\{1,z\}$.
If it is trivial, $b$ and $w$ are both unitriangular. Then $v$ and
its conjugate by $a$ belong to the centre of the unitriangular
subgroup. Otherwise $R_a^2=I$ because $z$ inverts the torus.
If the $(1,2)$ and $(2,3)$ blocks of $v$ are $\alpha$ and $x$,
those of $\,{}^a v$ are $\alpha R_a^{-1}$ and $R_a x$. The unipotent
part of $a$ affects only the $(1,3)$ block. Thus the only possible
nonzero block of $[v,{}^a v]-I$ is
$\alpha R_a x-\alpha R_a^{-1} x=0$.
\end{proof}

\subsection{Two groups over \texorpdfstring{$E$}{E}}
In order to verify \textup{(L)} and \textup{(T)}, we first pass
from the two integral matrix groups to groups over $E$. Let $H_1$
consist of the matrices
\[
 \begin{pmatrix}1&\alpha&b\\0&I_4&x\\0&0&1\end{pmatrix}
             \operatorname{diag}(1,\lambda R,1),
\]
where the row $\alpha$, column $x$ and scalar $b$ are arbitrary,
and $\lambda,t_1,t_2$ range independently over $E^*$. Let $H_2$
be the group of affine transformations on $\Mat_4(E)$ of the form
\[
             Y\longmapsto X+\lambda RY(R')^t ,
\]
where $X$ is arbitrary, $R,R'$ have independent parameters and
$\lambda\in E^*$. Under $x\otimes y\mapsto xy^t$ the linear parts
are $\lambda R\otimes R'$.

\begin{lemma}\label{images}
Every law of $\mathcal D$ holds in both $H_1$ and $H_2$.
\end{lemma}
\begin{proof}
Make the changes of basis over $E$ described above.
In $D_1$ retain the first coordinate of each outer block and the
whole middle block. The omitted outer indices cannot occur as
intermediate indices in a retained entry of a product, since the
outer diagonal blocks are diagonal. This projection is therefore
multiplicative. Multiply the resulting matrix by the scalar
character $\lambda$, determined by the first diagonal entry
$\lambda^{-1}$. The unitriangular factor is unchanged and the
diagonal part is $\operatorname{diag}(1,\lambda R,1)$. This gives
a homomorphism into $H_1$.

In $D_2$ use the dual split basis for the inverse transpose.
Retain the first block and the four coordinates in the second
block on which the action is $\lambda^{-1}(R')^{-t}$. Both
summands of the second block are invariant, so the projection
is again multiplicative. The projected matrix
\[
 \begin{pmatrix}I_4&X\\0&I_4\end{pmatrix}
       \operatorname{diag}(R,\lambda^{-1}(R')^{-t})
\]
acts by $Y\mapsto X+\lambda RY(R')^t$, as seen by conjugating
the upper block translations by its diagonal part.

For each projection, the integral upper blocks undergo invertible
linear changes over $E$ followed by surjective coordinate projections.
A polynomial vanishing on their images pulls back to a polynomial
vanishing on the entire integer grid. The pullback is zero and
surjectivity over $E$ makes the original polynomial zero. Now fix
the permutations in a tuple of elements. The entries of a word
minus the identity are polynomials in the free upper blocks and
Laurent polynomials in the multiplicative parameters, also for inverse
letters. First vary the upper blocks at fixed diagonal parts, then
vary the independent multiplicative parameters over the infinite set
$\langle\xi\rangle$. The polynomial argument of
Section~\ref{sec:groups} shows that every law of $\mathcal D$
holds for all parameters over $E$.
\end{proof}

\subsection{Verification of \textup{(L)}}
\begin{lemma}\label{intlift}
The group $\mathcal D$ satisfies \textup{(L)} for $p=2$.
\end{lemma}
\begin{proof}
Fix a law $f$ and the prefixes $g_j$ of \eqref{prefix}. We first
use the two-tag representation over $E$. For each tuple of
permutations, record the Laurent coefficients of every matrix
entry. These are integers. Write $b_j=[g_j]e_{i_j}$ for this
array, including all permutation tuples and the source index,
and let $P$ be the $\Z$-span of the $b_j$. Only finitely many coordinates occur, so $P$ is free
of finite rank. The map from $P\otimes_\Z P$ to arrays indexed by
pairs of coordinates is injective over $\Q$ and hence over $\Z$
by torsion-freeness.

Apply Lemma~\ref{images} to $H_2$. Choose two independent tuples
$\mathbf q,\mathbf q'$ in the two-tag group over $E$, and a pair
of tags $s,t$. At letter $i$ take
$\lambda_i=t_{i,s}t'_{i,t}$. The linear part on the tensor space
is then exactly the tensor product of the $s$-block of $q_i$ and
the $t$-block of $q'_i$. Setting the second tuple to one shows
that $[f]=I$ on either tag of the first tuple.

Vary the translation of letter $i$ alone. Each occurrence contributes
its prefix acting on this translation, with the negative sign and
the prefix through the letter at an inverse occurrence. The sum
of the operators is zero for each of the four ordered pairs of
tags. Assembling the four blocks gives
\begin{equation}\label{incidence}
       \sum_{j:i_j=i}\sigma_j[g_j](\mathbf q)
                         \otimes [g_j](\mathbf q')=0 .
\end{equation}
Setting the second tuple equal to one gives the signed linear
relation. Comparing Laurent coefficients over $E$ gives integral
identities
\[
          C_1=\sum_j\sigma_j b_j=0,\qquad
          \sum_j\sigma_j b_j\otimes b_j=0 .
\]
The second identity follows by taking pairs of independent Laurent
coefficients in \eqref{incidence} and restoring the index $i$ in
both slots.

The integral quadratic term of \eqref{prefix} is
\[
 C_2=\sum_{j<h}\sigma_j\sigma_h b_j\otimes b_h
                   +\sum_{\sigma_j=-1} b_j\otimes b_j .
\]
Consequently
\[
 C_2+\tau C_2=C_1\otimes C_1-\sum_j\sigma_j b_j\otimes b_j=0 .
\]
In an integral basis of $P$, the matrix of $C_2$ is skew-symmetric.
Since $2a=0$ in $\Z$ forces $a=0$, its diagonal is zero. Taking its strictly upper triangular part gives
$C_2=(1-\tau)Z$ over $\Z$. This step precedes reduction modulo two.

Reduce only the integral Laurent coefficients, keeping the split
parameters as indeterminates. The change-of-basis matrices over $E$
play no part in this reduction. We obtain an additive map from
$P$ to $E_\ell$ over $k=\overline{\F}_2$. Applying it in each tensor factor gives \eqref{lift} and $C_1(f)=0$. Likewise
$[f]=I$ reduces to the identity on both tags. In characteristic
two the action of $Q$ on $W$ is faithful. Indeed a scalar multiple
of $R$ can be the identity only if the permutation is trivial and
the scalar has square one, hence is one. Thus $f$ is a law of $Q$.

For arbitrary increments $u_i+v_i$ of degrees one and two, the
only extra term in the evaluation beyond the degree-one inputs is
\[
          \sum_i\left(\sum_{j:i_j=i}\sigma_j
                  [g_j](\mathbf q)^{\otimes2}\right)v_i .
\]
It vanishes by reducing \eqref{incidence} and then taking
$\mathbf q'=\mathbf q$. This proves \eqref{linear}.
\end{proof}

\subsection{Verification of \textup{(T)}}
\begin{lemma}\label{inttags}
The group $\mathcal D$ satisfies \textup{(T)} for $p=2$.
\end{lemma}
\begin{proof}
For a law $f$ use Lemma~\ref{images} with $H_1$. At letter $i$ take
$\alpha_i=(v_i^0)^tJ$, $x_i=v_i^1$, zero central entry and middle diagonal
block $\lambda_i R_i$. Write the corresponding block at prefix
$g_j$ as $B_j=\mu_j R(g_j)$. In the unitriangular coordinates
the central entry of the word is
\[
 \sum_{j<h}\sigma_j\sigma_h\alpha_{i_j} B_j^{-1}B_h x_{i_h}
                 +\sum_{\sigma_j=-1}\alpha_{i_j}x_{i_j}=0 .
\]
Indeed the transported row and column are $\sigma_j\alpha_{i_j}B_j^{-1}$
and $\sigma_j B_j x_{i_j}$. An inverse letter also contributes
$\alpha_{i_j}x_{i_j}$ to the central entry.

Since $R(g_j)^t J R(g_j)=J$, the pairing in the first sum equals
\[
 (\mu_j^{-1}R(g_j)v_{i_j}^0)^t J
                    (\mu_h R(g_h)v_{i_h}^1).
\]
For $h=j$ the same pairing is $\alpha_{i_j}x_{i_j}$. These are
exactly the terms of the ordered-tag coordinate of $C_2(f)$ with
tag scalars $\lambda_i^{-1},\lambda_i$ at each letter. The identity
holds over $E$ with arbitrary vectors and nonzero parameters.
For fixed permutations all coefficients are integral, so it holds
after reduction modulo two. This is \eqref{tagtest}, since every
pair of tag scalars of product one occurs in this way.
\end{proof}

\begin{proof}[Proof of Theorem~\ref{polycyclic}]
By Lemma~\ref{intlaw}, $\mathcal D$ satisfies $f_n\approx1$
for every even $n\ge2$. By Lemmas~\ref{intlift} and~\ref{inttags},
it satisfies \textup{(L)} and \textup{(T)}. Hence
$\mathcal D$ is nonfinitely based by Proposition~\ref{common}.
Since $\mathcal D$ is a polycyclic subgroup of $\GL_{20}(\Z)$,
the theorem follows.
\end{proof}

\par\medskip
\noindent\textbf{Acknowledgment.}\enspace
The authors acknowledge the use of AI tools for exploratory
discussions, assistance with developing and checking proofs, and
drafting and revising the text. The authors take full responsibility
for the content of this paper.

\end{document}